\documentclass[12pt]{article}

\usepackage{amssymb, amsmath, amsthm, color, marginnote, hyperref, cancel ,amscd, amsfonts,mathtools}
\usepackage{mathrsfs}

\usepackage{titlesec}

\titleformat*{\subsection}{\itshape}

\renewcommand{\P}{\mathbb{P}}

\newcommand{\Z}{\mathbb{Z}}

\newcommand{\ad}{\mathrm{ad}}

\newcommand{\Aut}{\mathrm{Aut}}

\newcommand{\codim}{\mathrm{codim}}
\newcommand{\Coker}{\mathrm{Coker}}
\newcommand{\Core}{\mathrm{Core}}

\newcommand{\Deg}{\mathrm{Deg}\,}

\newcommand{\Gal}{{\mathrm {Gal}}}

\newcommand{\Hom}{{\mathrm {Hom}}}

\newcommand{\Ind}{\mathrm{Ind}}

\newcommand{\Ker}{\mathrm{Ker\,}}

\newcommand{\LCore}{\mathrm{LCore}}

\newcommand{\Mat}{\mathrm{Mat}}

\newcommand{\Res}{\mathrm{Res}}

\newcommand{\Vect}{\mathrm{Vect}}
\newcommand{\Vir}{\mathrm{Vir}}
\newcommand{\Wr}{\mathrm{Wr}}

\renewcommand{\d}{\mathrm{d}}

\newcommand{\Der}{\operatorname{Der}}
\newcommand{\End}{\operatorname{End}}
\newcommand{\gr}{\operatorname{gr}}

\newtheorem*{citethm}{Theorem}

\newtheorem*{mainthm}{Main Theorem}
\newtheorem*{question}{Question}

\newtheorem*{MainA}{Theorem A}
\newtheorem*{MainB}{Theorem B}

\newtheorem*{FF}{Feigin-Fuks Theorem}
\newtheorem*{FKK}{Feigin--Kanel-Belov--Khoroshkin Theorem}
\newtheorem*{Fialowskithm}{Fialowski's Theorem \cite{Fialowski}}
\newtheorem*{Filippovthm}{Filippov's Theorem}

\newtheorem*{Goncharovathm}{Goncharova's Theorem}
\newtheorem*{Millionschikovthm}{Millionschikov's Theorem}

\newtheorem{lemma}{Lemma}
\newtheorem{lemmaext}[lemma]{Lemma (Extension of embeddings)}
\newtheorem{cor}[lemma]{Corollary}

\newcommand{\fa}{\mathfrak{a}}
\newcommand{\fb}{\mathfrak{b}}

\newcommand{\fg}{\mathfrak{g}}

\newcommand{\fh}{\mathfrak{h}}
\newcommand{\fm}{\mathfrak{m}}
\newcommand{\fn}{\mathfrak{n}}

\newcommand{\cF}{\mathcal{F}}
\newcommand{\cG}{\mathcal{G}}
\newcommand{\cH}{\mathcal{H}}

\newcommand{\cL}{\mathcal{L}}

\newcommand{\cR}{\mathcal{R}}
\newcommand{\cS}{\mathcal{S}}

\begin{document}

\title{On simple Lie algebras of GK-dimension one.}
\author{Olivier Mathieu\\[0.6em]
  \small Institut Camille Jordan, CNRS, UMR 5208\\
  \small Lyon 1 Universit\'e\\
  \small 69622 Villeurbanne Cedex, France\\[0.5em]
  \small Shenzhen International Center for Mathematics\\
  \small SUSTech, Shenzhen, China\\[0.5em]
  \small\href{mailto:mathieu@math.univ-lyon1.fr}
  {\nolinkurl{mathieu@math.univ-lyon1.fr}}}

\date{}
\maketitle
\begin{abstract}
Let $K$ be a field of characteristic zero. We investigate the following question: is every
simple Lie algebra of GK-dimension one isomorphic to the Lie algebra  of vector fields on a smooth affine curve?

We give an affirmative answer under additional
hypotheses on a filtration of the Lie algebra.


\end{abstract}
\tableofcontents

\section*{Introduction} Throughout, we work over a fixed field $K$ of characteristic zero. The purpose of this paper is to investigate simple Lie algebras of Gelfand–Kirillov dimension one. More precisely, we ask whether every such Lie algebra is isomorphic to the Lie algebra $\Vect_X$ of vector fields on a smooth affine curve $X$.

A {\it filtration} $\cF_*$ of a Lie algebra $\fg$ is an increasing family
$\cF_1\fg\subseteq \cF_2\fg\subseteq \cdots$ of finite-dimensional vector subspaces of $\fg$ satisfying the following axioms:
\begin{enumerate}
\item[(a)] {\it Compatibility:} $[\cF_m\fg,\cF_n\fg]\subseteq \cF_{m+n}\fg$
for all positive integers $m,n$.
\item[(b)] {\it Exhaustiveness:} $\bigcup_{n\geq 1}{\cF}_n\fg=\fg$.
\end{enumerate}

With the convention that $\cF_0\fg=0$, the {\it associated graded Lie algebra} is 

\centerline{$
\gr_\cF\fg
=\bigoplus_{n\geq 1}
\cF_n\fg/\cF_{n-1}\fg$,}

\noindent where the Lie bracket is induced by that of $\fg$. The filtration $\cF_*$ is called {\it finitely generated} if the Lie algebra $\gr_\cF\fg$ is finitely generated. Clearly, a Lie algebra admitting a finitely generated filtration is itself finitely generated.

We say that $\fg$ has {\it Gelfand--Kirillov dimension}   (GK-dimension) {\it one} if $\fg$ is infinite-dimensional and

\centerline{$\dim \, {\cF}_n\fg= O(n)$}

\noindent for some (equivalently, every) finitely generated filtration $\cF_*$.

\bigskip
Set $W=\Der K[z]$ and $\Vir=  \Der K[z,z^{-1}]$. The following classification is known:

\begin{citethm} Let $\fg$ be a simple Lie algebra of GK-dimension one. If $\fg$ admits a $\Z$-grading, then

\centerline{$\fg\simeq E\otimes W$ or $\fg \simeq E\otimes \Vir$,}

\noindent for some finite extension $E$ of $K$.
\end{citethm}

Indeed, when $K$ is algebraically closed, the result  follows from \cite{Mat86, Mat92}  while the descent argument is explained in
\cite{Mat26}. Since $W$ and $\Vir$ are the Lie algebras of vector fields on the affine line and the punctured affine line, respectively, this result suggests the following question:

\begin{question} Let $\fg$ be a simple Lie algebra of 
GK-dimension one. 

Is $\fg$ isomorphic to the Lie algebra 
$\Vect_X$ of vector fields on some smooth affine curve $X$?
\end{question}

We give an affirmative answer under additional hypotheses on the filtration.

\begin{mainthm} Let $\fg$ be a  simple  infinite-dimensional Lie algebra admitting a filtration $\cF_*$ such that
\begin{enumerate}
\item[(a)] $\gr_\cF \fg$ is Noetherian, and
\item[(b)] $\dim( \cF_n \fg/ \cF_{n-1} \fg)\leq 1$ for $n\gg0$.
\end{enumerate}

\noindent Then $\fg\simeq \Vect_X$ for some smooth affine curve $X$ whose unique point at infinity is rational. 
\end{mainthm}

\noindent Recall that a Lie algebra 
$\cL$ is called {\it Noetherian} if every subalgebra 
of $\cL$ is finitely generated. Observe that conditions (a) and (b) imply that $\fg$ has GK-dimension one.

\subsection*{Strategy of the proof.}
The proof proceeds in four steps.

\bigskip
\noindent {\it Step 1: Vanishing of cohomology.} 
We first  prove the following theorem.

\begin{MainA} Let ${\cL}\subset W$ be a graded subalgebra of finite codimension. Then 

\centerline{$H^k({\cL}, \Vir)=0$, for all $k\geq 0$.}
\end{MainA}

The proof relies on classical results of Goncharova
\cite{Goncharova} and Feigin--Fuks \cite{FF}.
Although only the cases $k\leq 2$  are needed for the proof of the Main Theorem, the inductive argument requires the vanishing of cohomology in higher degrees.

\bigskip\noindent
{\it Step 2: Classification of certain $\Z$-graded Lie algebras.} Every Noetherian Lie algebra $\cL$ has a largest
finite-dimensional ideal, called its {\it core}
and denoted by $\Core(\cL)$. The second step
is based on the following result:

\begin{MainB} Let ${\cL}$ be a $\Z$-graded Noetherian Lie algebra
such that 

\begin{enumerate}
\item[(a)] $\dim\cL_n\leq 1$ and $\cL_{-n}=0$ for $n\gg0$, 
\item[(b)] $\Core(\cL)=0$, and
\item[(c)]  $\gcd(\Deg \cL)=1$, 
where $\Deg \cL:=\{n\in\Z\mid \cL_n\neq 0\}$.
\end{enumerate} 

Then there exists a graded embedding
$\cL\hookrightarrow W$ whose image has finite codimension.
\end{MainB}

The proof relies on Theorem A for $k=1$  and on results of Fialowski \cite{Fialowski}, Millionschikov  \cite {Millionschikov} and the author \cite{MatJalg}.

\bigskip
\noindent{\it Step 3: Modification of the filtration of $\fg$.}
We cannot apply Theorem B directly, since the core of 
$gr_\cF\fg$ need not be trivial. We therefore modify the filtration so that the associated graded Lie algebra has trivial core. This requires allowing filtrations indexed by $\Z$ and bounded below. After a suitable reindexing, Theorem B yields a filtration  $\cG_*$  of $\fg$ such that $\gr_\cG\fg$ is isomorphic to a graded subalgebra of finite codimension in $W$.

\bigskip
\noindent{\it Step 4: Polynomial identities and reconstruction of the curve.} By Steps 2 and 3,$\fg$ is a  deformation of a graded
subalgebra of finite codimension in $W$.
Using Theorem A for $k=2$, we show that $\fg$ satisfies all polynomial identities of $W$.
Following an idea of Razmyslov \cite{Razmyslov}, we construct a commutative algebra $R(\fg)\subseteq \End \fg$. We then use Filippov's notion of a half-derivation~\cite{Filippov}
to show  that $R(\fg)$ is the coordinate ring of a smooth affine curve $X$ and that

\centerline{$\fg=\Vect_X:=\Der R(\fg)$.}

\subsection*{AI Usage Disclosure.}
The main question and the overall strategy of the proof are entirely due to the author. ChatGPT was used extensively to improve the style of the manuscript. While reviewing parts of the manuscript, ChatGPT suggested a nice argument for the proof of Lemma 9, which the author subsequently amended and refined. 

\subsection*{Acknowledgements}

We thank  I. Shestakov and E. Zelmanov for stimulating
discussions on polynomial identities and the work of 
Razmyslov \cite{Razmyslov}.

\section{Preliminaries}

Our ground field $K$ has characteristic zero, and $\overline K$ denotes its algebraic closure.

\subsection{Graded Lie algebras}

We always assume that the graded vector spaces 
$M=\oplus_{k\in\Z}\, M_k$ have finite-dimensional homogeneous components
and the index $k$ runs over the integers.
The {\it set of degrees} of $M$ is  

\centerline{ $\Deg(M):=\{i\mid M_i\neq 0\}$.}

\noindent For an integer $n$, we set

\centerline{$M_{\geq n}:=\oplus_{k\geq n} M_k$}

\noindent We similarly define $M_{\leq n}$, and
$M_{> n}:=M_{\geq n+1}$, 
 and $M_{< n}=M_{\leq n-1}$. A graded subspace $N\subset M$ is call
 a {\it tail} if $N$ contains $M_{\geq n}$ for some integer $n$.
 For a $\Z$-graded Lie algebra $\cL$, we also use the notations

\centerline{ $\cL^+=\cL_{>0}$ and $\cL^-=\cL_{<0}$.}

\smallskip
 For $n>0$, the Lie subalgebra $\cL(n):=\oplus_{k\in\Z}\, \cL_{kn}$ is called the $n$th {\it Veroneses subalgebra} of $\cL$. For 
 $\alpha\in\Z/n\Z$, the subspaces
 
 \centerline{$\cL(n; \alpha):=\oplus_{k\in\alpha}\, \cL_{k}$}
 
 \noindent are called  the {\it Veronese $\cL(n)$-modules}.

\centerline{}

\subsection{Virasoro and Witt algebras}

Since the terminology varies in the literature, we adopt the following conventions.
The (centerless) {\it Virasoro algebra} 

\centerline{$\Vir:=\Der K[z,z^{-1}]$}

\noindent has basis $\{e_k\mid k\in \Z\}$,
where $e_k=z^{k+1}\frac{\d}{\d z}$. Since

\centerline{$[e_m,e_n]=(n-m) e_{n+m}$,}

\noindent setting $\deg e_k=k$ defines a $\Z$-grading on $\Vir$. The {\it Witt algebra}  $W:=\Vir_{\geq -1}$ is isomorphic to
$\Der K[z]$. 

Under the natural identification

\centerline{$\Vir(n)=\Der K[z^n,z^{-n}]$.}

\noindent By a slight abuse of notation, we set 

\centerline{$W(n):=\Der K[z^n]$.}

\noindent Thus, for $n>1$, $W(n)$ differs from the $n$th Veronese subalgebra of $W$. 

The following result is folklore, see e.g. \cite{Mat26}.

\begin{lemma}\label{Hilbert} Every graded $K$-form of a tail of 
$\overline W:=\overline{K}\otimes W$ is isomorphic to a tail of $W$.
\end{lemma}

\begin{proof} Let $\cL$ be a graded $K$-form of a tail 
$\overline{\cL}$ of 
$\overline W$. Set 

\centerline{$D:=\Deg({\cL})$, 
$W_D:=\bigoplus_{i\in D}\,W_i $ and $\overline{W}_D:=\overline{K}\otimes_K\,W_D$.}

\noindent By assumption ${\overline \cL}={\overline W}_D$.

For $x\in {\overline K}^*$, let $\theta_x$ be the automorphism of ${\overline W_D}$ defined by 

\centerline{$\theta_x(e_k)=x^ke_k$.}

\noindent  Since $D$ contains almost all positive integers,
it is readily seen  that

\centerline{$\Aut_{gr}({\overline W}_D)=\{\theta_x\mid x\in {\overline K}^*\}\simeq {\overline K}^*$.}

 By Hilbert's Theorem 90
 
 \centerline{$H^1(\Gal(K), that {\overline K}^*)=1$.}
Hence, $W_D$ is the unique $K$-form of the graded Lie algebra 
${\overline W}_D$. Thus $\cL\simeq W_D$ as claim.
\end{proof}

\section{Proof of Theorem A}

This section is devoted to the proof of Theorem A. The proof relies on classical results of Goncharova \cite{Goncharova}    
and Feigin and Fuks \cite{FF}, together with a recent theorem of
Feigin, Kanel-Belov and Khoroshkin \cite{FKK}.

\subsection{Lie algebras of type \texorpdfstring{$FP_\infty$}.}

The notion of type $FP_\infty$ originates in group theory, in the work of J.-P. Serre \cite{Serre}, R. Bieri and B. Eckmann \cite{BE}, and K. Brown \cite{Brown}. To the best of my knowledge, it was first considered for Lie algebras by D. H. Kochloukova \cite{Kochloukova}, then \cite{Weigel}.  

A Lie algebra $L$ is said to be of {\it type $FP_\infty$} if the trivial module $K$ admits a  resolution

\centerline{$K\leftarrow P_0\leftarrow P_1\leftarrow\cdots$}

\noindent by finitely generated projective modules. The following lemma is well-known.

\begin{lemma}\label{FP} Let $L$ be a Lie algebra of type $FP_\infty$.
\begin{enumerate}
\item[(a)] The trivial module $K$ admits a free resolution

\centerline{$0\leftarrow K\leftarrow U(L)\otimes E(0)\leftarrow U(L)\otimes E(1)\leftarrow\cdots$.}

\noindent where each $E(k)$ is a finite-dimensional vector space.
\item[(b)] Moreover if $L$ is  graded, the previous resolution  can be chosen to be graded.
\item[(c)] Every Lie algebra $L'$ containing $L$ as a subalgebra of finite codimension is of type $FP_\infty$.
\end{enumerate}
\end{lemma}

\begin{proof} 
By \cite[Proposition 4.3 (iii), ch. VIII]{Brown}
the last kernel  of any finite partial resolution of $K$ by free modules of finite rank is finitely generated. Therefore any such resolution can be extended indefinitely, proving
Assertion (a).

The proof of Assertion (b) is similar, with the additional observation that any finitely generated graded module admits a finite set of homogeneous generators.

Now assume that $L$ is a subalgebra of finite codimension $m$ in
a Lie algebra $L'$. Fix a free resolution of the trivial 
$L$-module

\centerline{$0\leftarrow K\leftarrow U(L)\otimes E(0)\leftarrow U(L)\otimes E(1)\leftarrow\cdots$}

\noindent where each $E(k)$ is a finite-dimensional vector space.

Set $V=L'/L$, endowed with its natural $L$-module structure. Since $V$ is finite-dimensional, tensoring the resolution in (a) with $\bigwedge^j V$ yields a free resolution of $\bigwedge^j V$ by modules of finite rank. Here we use the fact that, for any finite-dimensional $\fg$-module $M$, the module $U(\fg)\otimes M$, endowed with the diagonal action, is free of rank $\dim M$.

Since induction from $\fg$ to $L$ is exact,  each term of the relative Chevalley–Eilenberg resolution

\noindent\centerline{ $0 \leftarrow K
\leftarrow U(L')\otimes_{U(L)} K
\leftarrow U(L')\otimes_{U(L)} \bigwedge^1 V
\leftarrow U(L')\otimes_{U(L)}
                \bigwedge^2 V
\leftarrow \cdots$}

\noindent admits a free resolution by modules of finite rank.
Since this resolution has finite length, repeated application of the mapping cone construction proves Assertion (c).
\end{proof}

\subsection{Graded cohomology versus ordinary cohomology}

A {\it weakly graded vector space} is a vector space endowed with a decomposition 

\centerline{$M=\bigoplus_{k\in \Z}\,M_k$} 

\noindent where the homogeneous components are allowed to be infinite-dimensional.
Its {\it graded dual}  $M^{(*)}$ is defined by 

\centerline{$M^{(*)}:=\oplus_k\, (M_k)^*$,  $(M^{(*)})_k:=(M_{-k})^*$.}

\noindent Let $\cL$ be a graded Lie algebra and $M$ a graded 
$\cL$-module.  The grading of $\cL$ and $M$ induces a grading of the chain complex 

\centerline{$C_*({\cL},M):=\bigwedge {\cL}\otimes M$.}

\noindent
Therefore, each  chain space $C_k({\cL},M)$ and each homology  space $H_k({\cL},M)$ is weakly  graded.
In general, the corresponding cochain space

\centerline{ $C^k({\cL},M):=\Hom(\bigwedge^k \cL, M)$}

\noindent need not be weakly graded.
A cochain $\omega\in C^k({\cL},M):=\Hom(\bigwedge^k{\cL},M)$
is called {\it homogeneous of degree $n$} if

\centerline{$\omega(\cL_{i_1},\dots,\cL_{i_k})
\subseteq M_{n+i_1+\cdots+i_k}$.} 

Let $C^*({\cL},M)_n$ denote the subcomplex of homogeneous cochains of degree \(n\), and let
$H^*({\cL},M)_n$ for its cohomology. The {\it graded cohomology} of 
$\cL$ with coefficients in $M$ is defined by

\centerline{
$H^*_{gr}({\cL},M):=\oplus H^*({\cL},M)_n$.}

\noindent By contrast, $ H^*({\cL},M)$ is called the {\it ordinary cohomology}.

\begin{lemma}\label{duality}

Let ${\cL}$ be a graded  Lie algebra of type $FP_\infty$ and let 
$M$ be a graded ${\cL}$-module. Then

\begin{enumerate}
\item[(a)] The canonical map   

\centerline{$H^*_{gr}({\cL},M)\to H^*({\cL},M)$}

\noindent is an isomorphism.

\item[(b)] Each homogeneous component  $H^k({\cL},M)_n$ of 
$H^*({\cL},M)$ is finite-dimen\-sional.

\item[(c)] There is a natural isomorphism of graded vector spaces

\centerline{$H^k({\cL},M)\simeq H_k({\cL},M^{(*)})^{(*)}$.}
\end{enumerate} 
\end{lemma}

\begin{proof}  By Lemma \ref{FP}(b),  the trivial module $K$ admits a 
graded free resolution of the form:

\centerline{$0\leftarrow K\leftarrow U(\cL)\otimes E(0)\leftarrow U(\cL)\otimes E(1)\leftarrow\cdots$}

\noindent where each  $E(k)$ is a finite-dimensional vector space. 
We can use this resolution to compute the homology and the cohomology. Since 

\centerline{$\Hom_\cL(U(\cL)\otimes E(k),M)\simeq \Hom(E(k),M)$}

\noindent $H^*(\cL, M)$ is the homology of the complex

\centerline{$\cdots\rightarrow \Hom(E(k),M)
\rightarrow \Hom(E(k+1),M)\rightarrow\cdots$.}

\noindent Since each term $\Hom(E(k),M)$ of the complex is a graded vector space, Assertions (a) and (b) are proved. Similarly, we observe that
$H_*(\cL, M^{(*)})$ is the homology of the complex 

\centerline{$\cdots\leftarrow (E(k)\otimes M^{(*)}
\leftarrow (E(k+1)\otimes M^{(*)}\leftarrow\cdots$.}

\noindent Since 

\centerline{
$\Hom(E(k),M)
\simeq
\big(E(k)\otimes M^{(*)}\big)^{(*)}$,}

\noindent Assertion (c) is proved .
\end{proof}

\subsection{A consequence of Goncharova's theorem}

\begin{Goncharovathm}  Let $n\geq 1$ be an integer. We have

\centerline{$\dim\, H_k(W_{\geq n})=
\binom{n+k-1}{k}+\binom{n+k-2}{k-1},\,$ for any $k\geq 0$.}
\end{Goncharovathm}

We shall only use the finite-dimensionality of $H_k(W_{\geq n})$, which also follows from\cite{FKK}.

\begin{cor}\label{corGoncharova} Let $\cL$ be a graded subalgebra of $W$ of finite codimension. Then 
\begin{enumerate}
\item[(a)] $\cL$ has type $FP_\infty$.
\item[(b)] Consequently $H^*({\cL},M)=H^*_{gr}({\cL},M)$
for any  graded $\cL$-module $M$.
\end{enumerate}
\end{cor}

\begin{proof} Let $n\geq 1$. Since $W_{\geq n}$ is a positively graded Lie algebra, the trivial module admits a minimal graded free resolution whose $k$th term is $H_k(W_{\geq n})\otimes U(W_{\geq n})$.

Therefore $W_{\geq n}$ is of type $FP_\infty$ by Goncharova Theorem. Since $\cL$ contains  $W_{\geq n}$ for some $n$, it follows from Lemma \ref{FP}(c) that the Lie algebra $\cL$ is also of type  $FP_\infty$, proving Assertion (a).  Using Lemma \ref{duality}(a), we deduce Assertion (b).
\end{proof}

\subsection{Homology of tensor density modules}\label{other known} 

For  $\delta\in K$, let 

\centerline{$F^\delta=K[z](\d z)^\delta$ and $\Omega^\delta=K[z,z^{-1}](\d z)^\delta$}

\noindent be the spaces of polynomial and Laurent polynomial tensor densities of weight $\delta$, respectively. 

The action of a vector field $\xi =f(z) \frac{\d}{\d z}$ is given by 

\centerline{$\xi.g(\d z)^\delta=\big(fg' + \delta f'g\big)(\d z)^\delta$.}

\begin{FF} We have

\centerline{$H_*(W_{\geq 1},\Omega_\delta)\neq 0 \implies 1-\delta=\frac{3r^2+r}{2}$ for some integer $r\in\Z$.}
\end{FF}

The following result, conjectured by I.M. Gelfand has been proved in \cite{FKK}.

\begin{FKK} Let $\cL$ be a graded Lie algebra of finite codimension in $W_{\geq 1}$. 

Then $H_\ell({\cL}, F^\delta)$ is finite-dimensional for any $\ell$ and $\delta$.
\end{FKK}

\subsection{Vanishing of homology with coefficients in \texorpdfstring{$\Omega^2$}.}

\begin{lemma} Let $\cL$ be a graded subalgebra of $W_{\geq 1}$ of finite codimension. Then

\centerline{$H_*({\cL}, \Omega^2)=0$.}
\end{lemma}

\begin{proof} We argue by induction on  $\dim W_{\geq 1}/{\cL}$.

When this dimension is zero, that is ${\cL}=W_{\geq 1}$ the statement follows from Feigin-Fuks theorem. Otherwise, let  $k$ be the larger
integer  that $e_k\notin {\cL}$. Clearly $e_k$ normalizes ${\cL}$.

We claim that 
$H_l({\cL}, \Omega^2_{\geq n})$ is  finite-dimensional
for all $\ell$ and $n\leq 2$. For $n=2$, this follows from 
the theorem of Feigin, Kanel-Belov and Khoroshkin
since $\Omega^2_{\geq 2}=F^2$. Moreover 

\centerline{$H_l({\cL}, \Omega^2_{\geq n}/\Omega_{\geq 2})$} 

\noindent is also  finite-dimensional by Corollary \ref{corGoncharova}, which proves the claim.

 Since

$$H_*({\cL}, \Omega^2)=\varinjlim_{n\to-\infty} H_*({\cL}, \Omega^2_{\geq n})$$

\noindent the action of $e_k$ on $H_*({\cL}, \Omega^2)$  is locally finite. As $e_k$ has positive degree, this action is locally nilpotent. 

Set ${\cL}'=Ke_k\oplus {\cL}$. The Hochschild–Serre spectral sequence
provides short exact sequences

\centerline{$0\to H_0(K e_k, H_{\ell+1}({\cL}, \Omega^2))
\to H_{\ell+1}({\cL}', \Omega^2)\to 
H_1(K e_k, H_{\ell}({\cL}, \Omega^2))\to 0$.}

\noindent By induction  $H_{\ell+1}({\cL}', \Omega^2)=0$, therefore

\centerline{$H_{\ell}({\cL}, \Omega^2)^{e_k}\simeq H_1(K e_k, H_{\ell}({\cL}, \Omega^2))$}

\noindent vanishes, that is $e_k$ acts injectively on $H_*({\cL}, \Omega^2)$.  Since it has been proved that $e_k$ acts locally nilpotently, we conclude that $H_*({\cL}, \Omega^2)=0$.
\end{proof}

We now prove a stronger version of the previous lemma

\begin{lemma}\label{HomologyVanishing} Let $\cL$ be a graded subalgebra of $W$ of finite codimension. Then

\centerline{$H_*({\cL}, \Omega^2)=0$.}
\end{lemma}

\begin{proof} In view of the previous lemma, we can assume
that ${\cL}\not\subset W_{\geq 1}$. 

\smallskip
First we consider the case ${\cL}\subset W_{\geq 0}$. Thus we have

\centerline{${\cL}=Ke_0\ltimes {\cL}'$}

\noindent where ${\cL}'={\cL}\cap W_{\geq 1}$. Since it has been proved that $H_*({\cL}', \Omega^2)=0$, we deduce the result from the Hochschild–Serre spectral sequence.

\smallskip
Next we consider the case ${\cL}\not\subset W_{\geq 0}$. Clearly, this implies that ${\cL}=W$.  We will prove that both
$H_*(W, F^2)$ and $H_*(W,\Omega^2/ F^2)$ vanish, which implies the lemma for $W$.

For the first vanishing claim, we observe that the complex 
$\bigwedge W\otimes F^2$ is positively graded. Since $W$ contains $e_0$, the only possible degree of  $H_*(W, F_2)$ is $0$. We deduce that $H_*(W, F_2)=0$. 

For the second claim, we note that
$e_{-1}$ acts injectively on $\Omega^2/F^2$, and therefore

\centerline{$\Omega^2/F^2\simeq \Ind_{W_{\geq 0}}^W\, K_{1}$}

\noindent where $K_{1}$ is the one-dimensional $W_{\geq 0}$-module on which $e_0$ acts by multiplication by one. The complex 
$\bigwedge W_{\geq 0}\otimes K_1$ is positively graded, therefore 

\centerline{$H_*(W_{\geq 0}, K_1)=0$.}
\noindent By Shapiro's Lemma, we have proved the vanishing of  $H_*(W,\Omega^2/F^2)$.
\end{proof}

\subsection{Conclusion of the proof.}

\begin{MainA}\label{thmA} Let $\cL\subset W$ be a graded Lie subalgebra of
finite codimension. Then we have

\centerline{$H^*({\cL}, \Vir)=0$.}
\end{MainA}

\begin{proof} The invariant residue pairing

\centerline{$
\left\langle f(z)\frac{d}{dz},g(z)(dz)^2\right\rangle
=\Res_{z=0}f(z)g(z)\,dz$}

\noindent identifies $\Vir$ with the graded dual of $\Omega^2$.
By Corollary \ref{corGoncharova}, $\cL$ is of
$FP_\infty$ type, hence by Lemma \ref{duality} and \ref{HomologyVanishing}

\centerline{$H^k({\cL}, \Vir)\simeq H_k({\cL}, \Omega^2)^{(*)}=0$.}

\noindent  This completes the proof.

\end{proof}

\section{Weakly Noetherian Lie algebras}

A Lie algebra $L$ is called {\it Noetherian} if every subalgebra   is finitely generated. Following \cite{Mat26}, we call $L$ 
{\it weakly Noetherian} if every subalgebra $\fm$  satisfies

\centerline{$\dim \fm/[\fm,\fm]<\infty$.}

As shown in \cite{Mat26} and illustrated below, weak Noetherianity imposes strong restrictions on the structure of a Lie algebra.
Clearly, Noetherianity implies weak Noetherianity. For $\Z$-graded Lie algebras, the converse also holds \cite{Mat26}. Nevertheless, we shall distinguish between the two notions in order to make explicit which hypothesis is used in each argument.

The {\it core} of a Lie algebra $L$,
denoted by $\Core(L)$, is
the sum of all its finite-dimensional ideals. We also define the {\it large core} of $L$ by

\centerline{$\LCore(L):=\{x\in L\mid \dim [L,x]<\infty\}$.}

\noindent Equivalently, the large core consists of those elements $x$ whose centralizers $C_L(x)$ have finite codimension in $L$.
Clearly 
$\LCore(L)$ is an ideal and 

\centerline{$\Core(L)\subseteq\LCore(L)$.}

Following Filippov \cite{Filippov},  we call a linear map $D:L\to L$ a {\it half-derivation} if

\centerline{$D([x,y])=\frac{1}{2} \big([D(x), y]+[x, D(y)]\big)$.}

 \begin{lemma}\label{core} Assume that $L$ is weakly Noetherian.   
 \begin{enumerate}
 \item[(a)] The ideals $Core(L)$ and $\LCore(L)$ coincide and are finite dimensional.
  \item[(b)] For every subalgebra $\fm\subset L$ of finite codimension,
  
\centerline{$\Core(\fm)=\Core(L)\cap \fm$.} 
 \item[(c)] Let $\partial:L\to L$ be a derivation or a 
 half-derivation. If $\partial$ has finite rank, then
 
 \centerline{ $\partial L\subset  \Core(L)$.}
 \end{enumerate}
 \end{lemma}

 \begin{proof} Let $\fa$ be a maximal abelian subalgebra of
$\LCore(L)$. By weak Noetherianity, $\fa$
is finite-dimensional. Hence $C_L(\fa)$ has finite
codimension in $L$, since it is the intersection of the centralizers of the elements of a basis of $\fa$. By maximality,

\centerline{$
  \fa=\LCore(L)\cap C_L(\fa)$.}

Thus $\fa$ has finite codimension in $\LCore(L)$,
which is therefore finite-dimensional. This proves~(a).

Since $\fm$ has finite codimension in $L$, we have

\centerline{$
  \LCore(\mathfrak m)
  =\LCore(L)\cap\fm$.}

\noindent Applying~(a) to both $\fm$ and $L$ gives~(b).

Finally, let $\partial$ be as in~(c). In either case,

\centerline{
  $[L,\partial x]\subseteq \partial L+[\partial L,x]
  \qquad\text{for all }x\in L$.}

\noindent Since $\partial$ has finite rank, the right-hand side is finite-dimensional.
Hence $\partial x\in\LCore(L)$ for every $x\in L$,
and~(c) follows from~(a).
\end{proof}
 
\begin{lemma}\label{nilder} Let $\partial$ be a nilpotent derivation of a weakly Noetherian Lie algebra $L$. Then.

\begin{enumerate}
\item[(a)] $\cL^\partial:=\Ker\partial$ has finite codimension, and
\item[(b)] $\partial\,L\subset \Core(L)$.
\end{enumerate}
\end{lemma}

\begin{proof} We have $\partial^m=0$ for some integer $m$. For $r\geq 1$, set $L(r)=\Ker\partial\cap \partial^r L$. If 
$x=\partial^r a$ is in  $L(r)$ and $y=\partial^s b$ is in $L(s)$, then

\centerline{$
\partial^{r+s}[a,b]
=\binom{r+s}{r}[x,y].$}

Therefore

\centerline{$[L(r),L(s)]\subset L(r+s)$ for any integers $r, s$,}

\noindent which implies that $L(1)$ is a nilpotent subalgebra. Weak Noetherianity implies that $L(1)$ is finite-dimensional.

Clearly we have

\centerline{$\dim \partial L=\sum_{r=1}^{m-1}\dim L(r)\leq
(m-1)\dim L(1)<\infty$}

\noindent It follows that $L^\partial$ has finite codimension, which proves Assertion (a). Assertion (b) 
follows from Lemma \ref{core} (a).
\end{proof}
 
 \begin{lemma}\label{Kreknin} Let $\cL$ be a $\Z$-graded  Noetherian Lie algebra. If some Veronese subalgebra $\cL(n)$ is finite-dimensional, then
 $\cL$ is finite-dimensional.
 \end{lemma}

 \begin{proof} Since $\cL_0$ is finite-dimensional, it suffices to prove that $\cL^+$  and $\cL^-$ are finite-dimensional. Reversing the grading if necessary, we may therefore assume that $\cL$ is positively graded. Since $\cL(n)$ is finite-dimensional,  replacing $\cL$ by a sufficiently small tail, we may further assume that $\cL(n)=0$.

 Then the decomposition
 
 \centerline{$\cL=\oplus_{\alpha\in \Z/n\Z}\, \cL(n;\alpha)$}
 
 \noindent is a $\Z/n\Z$-grading of $\cL$, whose degree-zero component vanishes. Therefore, by Kreknin's Theorem \cite{Kreknin}, the Lie algebra 
$\cL$ is solvable. By Lemma 9-e of \cite{Mat26}, a  Noetherian solvable Lie algebra is finite-dimensional, which completes the proof.
 \end{proof}

\section{Noetherian multiplicity-free graded Lie algebras}

Let $\cH$ denote the class of positively graded Lie algebras $\cL$ satisfying the following conditions:
\begin{enumerate}
\item[(a)] $\cL$ is  Noetherian, and
\item[(b)] $\dim\cL_n\leq 1$ for every positive integer $n$.
\end{enumerate}

\subsection{Homogeneous derivations of positive degree.}

We first investigate homogeneous derivations of positive degree of Lie algebras in $\cH$.

\begin{lemma}\label{locnil} Let $\cL\in \cH$, and let $\partial$ be a locally nilpotent homogeneous derivation of degree $d>0$. Then 
\begin{enumerate}
\item[(a)] $\partial$ is nilpotent,
\item[(b)] $\cL^\partial$ has finite codimension, and
\item[(c)] $\partial\cL\subset \Core(\cL)$.
\end{enumerate}
\end{lemma}

\begin{proof}  Set $E=\cL^\partial$. Since \(E(d)\) is positively graded and $E(d)/[E(d),E(d)]$ is finite-dimensional, the Lie algebra $E(d)$ is generated by finitely many homogeneous elements 
$u_1,\dots,u_m$
of degrees  $dr_1,\dots,d r_m$, respectively . 

Choose a positive integer $r\geq r_i$ for all $i$, and set

\centerline{$F=\Ker\partial\cap \partial^r(\cL)$.} 

We claim that $[E(d),F]=0$. Let $b=\partial^r a$
be a homogeneous nonzero element of $F$, with $a$ homogeneous. 
For each $i$, the elements 

\centerline{$[u_i,\partial^{r-r_i} a]$ and $b$}

\noindent   the same degree, thus $[u_i,\partial^{r-r_i} a]\in K b$. Since $\partial b=0$, we obtain that

\centerline{$ [u_i,b]=[u_i,\partial^r a]=\partial^{r_i}\big([u_i,\partial^{r-r_i} a]\big)=0$}

\noindent proving the claim.

Since $F(d)\subseteq E(d)$, the Lie algebra $F(d)$ is abelian. Hence $F(d)$ is finite-dimensional by  Noetherianity, and so is $F$ by
 Lemma \ref{Kreknin}.

Choose $N$ such that $F\cap \cL_{>N}=0$. Since $\partial$ is locally nilpotent and $\partial^r \cL_{>N}\cap \cL_{>N}^\partial=0$, we deduce that $\partial^r \cL_{>N}=0$. We readily seen that

\centerline{$
\partial^{N+r}\cL\subset \partial^r\cL_{>N}= 0$,}

\noindent proving Assertion (a).

 Assertions (b) and (c) follow from Lemma \ref{locnil}. 
\end{proof}

We now strengthen  Lemma \ref{locnil}:

\begin{lemma}\label{locnilplus} Let $\cL$ be a  Lie algebra of class $\cH$, and let $\partial$ be a homogeneous derivation of degree $d>0$. If 
$\partial\vert_{\cL(d)}$ is locally nilpotent, then 
$\partial$ is nilpotent.
\end{lemma}

\begin{proof} Set $G=\cL(d)^\partial$. By Lemma \ref{locnil}, $G$ is a subalgebra of finite codimension in ${\cL(d)}$. 

Assume now that $\partial$ is not locally nilpotent. Then there exist
some $\alpha\in\Z/d\Z$ and an integer $N$ such that some
tail $H:={\cL(d;\alpha)}_{\geq{N}}$ of the Veronese module ${\cL(d;\alpha)}$
is a free $K[\partial]$-module of rank one.  
Without loss of generality,
we can assume that $\cL$ is generated by $G$ and $H$.

Since
$\End_{K[\partial]} H\simeq K[\partial]$ is commutative, we deduce that

\centerline{$[[G,G],H]=0$,}

\noindent  therefore $[G,G]$ is an ideal of $\cL$. Set
$\cL'=\cL/[G,G]$. By hypothesis, we have $\cL'(d)=G/[G,G]$. By Noetherianity
$\cL'(d)$ is finite-dimensional, thus by Lemma \ref{Kreknin} the Lie algebra
$\cL'$ is finite-dimensional, which contradicts the fact that $\cL'$ contains 
the free $K[\partial]$-module of rank one $H$.

By contradiction, we deduce that $\partial$ is locally nilpotent. The conclusion follows from Lemma 4.
\end{proof}

\begin{lemma}\label{dimcodim} Let $\cL\in\cH$, and let $\partial$ be a  homogeneous derivation of degree $d>0$. Then
\begin{enumerate}
\item[(a)] $\cL^\partial$ has finite dimension or finite codimension.
\item[(b)] If $\Core({\cL})=0$ and $\partial\neq 0$, then 
both $\Ker \partial$ and $\Coker \partial$ are finite-dimensional 
\end{enumerate}
Consequently, $\Core(\cL(n))=\Core(\cL)\cap \cL(n)$.
\end{lemma}

\begin{proof} 
Assume that  $\codim \cL^\partial=\infty$ and show that 
$\dim\cL^\partial<\infty$.  By Lemmas \ref{nilder} and \ref{locnilplus}, $\partial\mid_{\cL(d)}$ is not locally nilpotent.
Hence $\cL(d)$ contains a homogeneous element $x$ which generates a 
torsion-free $K[\partial]$-module. It follows that
$\cL(d)^\partial$ is finite-dimensional. By Lemma \ref{Kreknin},
$\cL^\partial$ is finite-dimensional, which proves Assertion (a).

Assume now that $\Core({\cL})=0$ and $\partial\neq 0$. Then by Lemma 
\ref{core}(c), $\partial$ has infinite rank, thus $\cL^\partial$ has finite dimension. It follows that, as a $K[\partial]$-module, 
${\cL}$ contains a free $K[\partial]$-module of finite codimension, thus both $\Ker \partial$ and $\Coker \partial$ are finite-dimensional.

For the last assertion, it is enough to prove that

\centerline{$\Core(\cL(n))=0$ if $\Core(\cL)=0$.}

We can assume that $\cL$ is infinite-dimensional and $\Core(\cL)=0$.
Let $x\in \cL(n)$ be a non-zero homogeneous element. 
By Lemma \ref{Kreknin}, $\cL(n)$ is infinite-dimensional
and by Assertion (a) $\cL^{\ad(x)}$ is finite-dimensional.
Therefore $\ad(x)\mid_{\cL(n)} $ has infinite rank, which shows that
$x\notin \Core(\cL(n))$.
\end{proof}

\subsection{Consequences of the triviality of the core.}
Let $\Z^+$ be the set of positive integers.
We say that a subset $B$ of a set $A$ is {\it cofinite} if the complement of $B$ is finite. We say that two subsets $A$ and $B$ of $\Z$ are {\it commensurable}, and we write $A\sim B$, if their symmetric difference is finite.

\begin{lemma}\label{degree} Let $\cL\in \cH$ have a trivial core, and set

\centerline{$d= \gcd \Deg(\cL)$.}

 Then $\Deg(\cL)$ is cofinite in $d\Z^+$.
\end{lemma}

\begin{proof} Set $D=\Deg(\cL)$. The set 

\centerline{$H:=\{n\in\Z\mid  D\sim n+D$}

\noindent  is  a subgroup of $\Z$. 
For each $n\in D$, choose a nonzero $x\in \cL_n$. Since $\cL$ has trivial core, Lemma \ref{dimcodim}(b), applied to $\ad(x)$, yields

\centerline{$D\sim n+D$.}

Hence $H$ contains $D$, and therefore $d\in H$.
It follows that $n+d\in D$ for every sufficiently large $n\in D$,
which proves the assertion. 
\end{proof}

\begin{lemma}\label{com} Let $\cL\in\cH$ have a trivial core. Then every finite-dimensional graded subalgebra is commutative.
\end{lemma}

\begin{proof} Let $\fm$ be finite-dimensional graded subalgebra. Since $\fm$ is positively graded, it is nilpotent.Therefore, if $\fm$ is not commutative, it contains a graded Heisenberg subalgebra of dimension three. That is, there are homogeneous elements $a, b, z$ such that

\centerline{$[a,b]=z, [a,z]=0,$ and  $[b,z]=0$ with $z\neq 0$.}

The hypothesis $\Core({\cL})=0$ implies that $\cL$ is infinite-dimensional and,
by Lemma \ref{dimcodim}, $\ad(z)$ acts injectively on $\cL_{\geq N}$ for some $N$. Therefore $M:=\cL_{\geq N}$ is a free $K[z]$-module of rank $r$, for some 
positive integer $r$. Relative to a suitable basis of $M$, 
$\ad(a)$ and $\ad(b)$ can be 
represented by some $r \times r$ matrices $A, B\in\Mat_d(K[z])$. The relation
$[a,b]=z$ can be rewritten as

\centerline{$[A,B]=z\,1_d$,}

\noindent where $1_d$ is the identity matrix. Taking traces gives $0=rz$, a contradiction.
\end{proof}

\begin{lemma} \label{torsionfree} Let $\cL\in \cH$ have trivial core. If $a, b$ are homogeneous elements in $\cL$ and $[a,b]\neq 0$, then

\centerline{$\ad^n(a)(b)\neq 0\qquad\text{for all }n\geq1$.}
\end{lemma}

\begin{proof}  Assume otherwise, that is $\ad^n(a)(b)= 0$ for a certain $n\geq 2$. 

Let $\cL'$ be the Lie algebra generated by $a$ and $b$. The inner derivation
$\ad(a):\cL'\to\cL'$ is locally nilpotent.  Therefore 
$[a,\cL']\subset\Core{\cL'}$. Since $\Core{\cL'}$ is finite-dimensional, it follows that $a$ belongs to $\Core{\cL'}$. Since the ideal generated by $a$ has codimension $\leq 1$, we conclude that $\cL'$ is finite-dimensional. By
Lemma \ref{com}, $\cL'$ is commutative, contradicting
the relation $[a,b]\neq 0$.
\end{proof}

\section{Proof of Theorem B}

The proof of Theorem B proceeds in three stages. First, using Fialowski’s classification, we determine the Veronese subalgebras of sufficiently large index. We then use Millionschikov’s classification of thread modules to show that a tail of $\cL$ is isomorphic to a tail of the Witt algebra. Finally, we use the vanishing of the first cohomology established in Theorem A to extend this isomorphism to a graded embedding of $\cL$ into the Witt algebra, after rescaling the grading.

\subsection{Veronese subalgebras.}

Let $\cS$ denote the class of positively graded Lie algebras 
$\cL=\oplus_{i\geq 1}\cL_i$  satisfying
\begin{enumerate}
\item[(a)] $\cL$ is generated by $\cL_1$ and $\cL_2$, and
\item[(b)] $\dim\cL_i=1$ for all $i\geq 1$.
\end{enumerate}

Three familiar examples of Lie algebras in $\cS$
are the positive part $W^+$ of the Witt algebra
and the positive parts $\fn_1$ and $\fn_2$ of the
affine Lie algebras of types $A_1^{(1)}$ and $A_2^{(2)}$,
respectively.

Two further examples are the Lie algebra $\fm_1$ with brackets

\centerline{$[e_1, e_i]=e_{i+1}$ for $i>1$ and $[e_i, e_j]=0$ for $i,j>1$,}

\noindent and the Lie algebra $\fm_2$ with brackets

\centerline{$[e_1, e_i]=e_{i+1}$ for $i>1$, $[e_2, e_i]=e_{i+2}$ for $i>2$ and $[e_i, e_j]=0$ for $i,j>2$,}

\noindent where $e_i$ spans the homogeneous component
of degree $i$.

Finally, there is a family of Lie algebras
$\fg(\lambda_8,\lambda_{12},\lambda_{16},\ldots)$
depending on countably many parameters
$\lambda_{4k}\in\P^1$, $k\geq 2$
(see \cite{Fialowski}).

\begin{Fialowskithm} Up to isomorphism, the above list exhausts $\cS$.
\end{Fialowskithm}

See also \cite{ShalevZelmanov}.

\begin{lemma}\label{Veronese}
Let $\cL\in \cH$ have trivial core.
If ${\cL}_d$  and ${\cL}_{2d}$  are nonzero for some $d>0$, then

\centerline{$\cL(d)\simeq W^+(d)$.}
\end{lemma}

\begin{proof} By Lemma \ref{Kreknin} and Lemma \ref{dimcodim} the subalgebra 
$\cL(d)$ is infinite-dimen\-sional and its core is trivial. Therefore we can assume
$d=1$. Choose nonzero elements  $a\in{\cL}_1$  and $b\in {\cL}_2$.  

We first prove that $[a,b]\neq 0$. Assume otherwise. By Lemma \ref{dimcodim},
a certain tail $M:=\cL_{\geq n}$ is a free $K[\ad(a)]$-module of rank one. It follows readily that $\ad(b)\vert_M=\lambda \ad^2(a)\vert_M$. By Lemma \ref{dimcodim}, the kernel of $\ad(b)$ is 
finite-dimensional, thus $\lambda\neq 0$. Rescaling $b$, we may assume that $\lambda=1$.

Thus for any $u,v\in M$, we have

\noindent
\begin{align*}
2[[a,u],[a,v]]&=\ad^2(a)([u,v])- [\ad^2(a)(u),v]- [u, \ad^2(a)(v)]\\
&= [b,[u,v]]-[[b,u],v]- [u,[b,v]\\
&=0
\end{align*}

\noindent that is $[a,M]$ is an infinite-dimensional commutative subalgebra,
which contradicts  Noetherianity.

By Lemma \ref{torsionfree}  

\centerline{$\ad^{n-2}(b)\neq 0\qquad\text{for every }n\geq2$.} 

\noindent Hence

\begin{enumerate}
\item[(a)] ${\cL}$ is generated by ${\cL}_1$ and ${\cL}_2$,
\item[(b)] $\dim {\cL}_n=1$ for any $n\geq 1$.
\end{enumerate}

\noindent By Fialowski’s theorem, $\cL$ is isomorphic to one of the Lie algebras listed above. Among these,
$W^+$ is the only one  containing no infinite-dimensional abelian subalgebra. Hence  $\cL\simeq W^+$. 
\end{proof}

\subsection{Veronese modules.}

A  graded $W^+$-module $V=\oplus_{n\geq k } V_n$ is called a 
{\it thread module} if 

\centerline{$\dim V_n=1$ for all $n\geq k$,}

\noindent  where $k$ is a given integer. In contrast to  the original definition of \cite{FFR}, we require that $\Deg(V)$  is an infinite interval of the form $[k,\infty)\cap \Z$.

The main examples of thread modules are tails of tensor density modules defined as
follows. 
Given two scalars $\delta$ and $u$, let $\Omega_u^\delta$ be the space of tensor densities of the form $z^\mu P(z) \big(\frac{\d z}{z}\big)^\delta$, where $P(z)$ is a Laurent polynomial. With the notation of subsection \ref{other known}, we have
$\Omega^\delta_{\delta}=\Omega^\delta$.

It admits a decomposition 

\centerline{$\Omega_u^\delta=\oplus_{n\in\Z}\,(\Omega_u^\delta)_n$,}

\noindent  where $(\Omega_u^\delta)_n=K.v_n$,  $v_n:=z^{u+n} ( \frac{\d z}{z})^\delta$. The action of  $\Vir$ is defined by 

\centerline{$e_m.v_n= (u+n+\delta m) v_{n+m}$,}

\noindent  The tail $(\Omega_u^\delta)_{\geq k}$ is a thread module for $W^+$. We call the parameters $u$ and $\delta$  the {\it monodromy} and the {\it degree} of the tail. They are well defined, except if $\delta=0$ or $1$.

Following \cite{Millionschikov}, we say that a thread module $V$ is of 
{\it type $(1,1,\dots)$} if $e_1$ acts injectively on $V$. For example the {\it constant module} $C_{1,x}$ has basis $\{ v_n\mid n\geq k\}$ and the action is defined by

\centerline{$e_1.v_n=v_{n+1}$, $e_2.v_n=x v_{n+2}$, and $e_k.v_n=0$ for $k\geq 3$.} 

\noindent 
It is clear that 

\centerline{$
(\Omega_u^\delta)_{\geq k}
\text{ is of type }(1,1,\ldots)
\quad\Longleftrightarrow\quad
-u-\delta\notin\Z_{\geq k}$.}

\begin{enumerate}
\item[(a)] $u+\delta$ is not an integer, or
\item[(b)] $u+\delta$ is  an integer and $k>-\mu-\delta$. 
\end{enumerate}

The following result is an immediate consequence of 
\cite[Theorem 3.2]{Millionschikov}.

\begin{Millionschikovthm} Let $V:=\oplus_{n\geq k}\,V_n$ be a thread module
of type $(1,1,...)$. Then  either $V$ is a constant module or

\centerline{$V_{\geq k+1}\simeq (\Omega_u^\delta)_{\geq k+1}$,}

\noindent  for some $u, \delta\in K$. 
\end{Millionschikovthm}

Even when \(V\) is not a constant module, \(V\) itself need not be a tail of a tensor density module.
The possible extensions

\centerline{$0\to V_{\geq k+1}\to V\to V_k\to 0$}

\noindent are explicitly described in \cite{Millionschikov}.

We now show that the action of a Veronese subalgebra on each of the corresponding Veronese modules eventually coincides with the adjoint action of the Witt algebra.

\begin{lemma}\label{basis} Let $\cL\in\cH$
have a trivial core, and assume that $\Deg(\cL)\supset\Z_{\geq p}$ for some positive $p$. 

Then ${\cL}$ admits a homogeneous basis 

\centerline{$\{v_i\mid i\in\Deg(\cL)\}\qquad v_i\in \cL_i$,}

\noindent such that
\begin{enumerate}
\item[(a)]  $[v_{pk}, v_{p\ell}]=p(\ell-k) v_{p(k+\ell)}$.
\item[(b)] There is an integer $C_1(p)$ such that
such that $[v_{pk},v_i]=(i-pk) v_{i+pk}$ whenever $i\geq C_1(p)$
\end{enumerate}
\end{lemma}

\begin{proof}
 By Lemma \ref{Veronese}, the Lie subalgebra $\cL(p)$ is isomorphic to $W^+(p)$, thus it admits a homogeneous basis 
$\{ v_{pk}\mid k\geq 1\}$ with bracket $[v_{pk}, v_{p\ell}]=p(\ell-k) v_{d(k+\ell)}$, which proves Assertion (a).

Fix a residue class $\alpha\in\Z/p\Z$. By Lemma \ref{dimcodim}, 
both $v_p$ and $v_{3p}$ act injectively on a sufficiently small tail
of the Veronese module $\cL(p; \alpha)$. The injectivity of $v_{3p}$ excludes the constant modules.Therefore,
 by Millionschikov Theorem, we may choose a homogeneous basis
$\{v_i\mid i\in\Deg(\cL(p;\alpha)\}$ 
 
such that

\centerline{$[v_{pk},v_j]=(j+\delta pk +u) v_{j+pk}$, for $i\gg 0$}

\noindent for some scalars $\delta$ and $u$, which depend only on $\alpha$.

It remains to prove that  $\delta=-1$ and $u=0$. To determine these parameters, we compare the actions of two Veronese subalgebras on their common homogeneous component.

Let $q\in \alpha$ with $q\geq p$. By Lemma \ref{Veronese},
$\cL(q)$  admits a homogeneous basis $\{w_{qk}\mid k\geq 1\}$ 
satisfying  

\centerline{$[w_{qk}, w_{q\ell}]=q(\ell-k) w_{q(k+\ell)}$.}

The two bases $\{v_{pqk}\mid k\geq 1\}$ and $\{w_{pqk}\mid k\geq 1\}$ of $\cL(pq)$  differ by a graded automorphism.
Hence, there exists $c\in K^*$ such that

\centerline{$w_{pqk}=c^k v_{pqk}$.}

It follows that, for a given integer $i$, the ratio of the two  maps 

\centerline{$\ad^2(v_{pq}), \ad(v_{2pq}): {\cL}_{i}\to{\cL}_{i+2pq}$}

\noindent  is equal to  the ratio of the maps 

\centerline{$\ad^2(w_{pq}), \ad(w_{2pq}): {\cL}_{i}\to{\cL}_{i+2pq}$.}

\noindent Of course, this ratio is only defined when these maps are not zero, which is the case for almost all $i\in\Z^+$.

Choose now any $i\in\alpha\cap q\Z$ be a positive integer sufficiently large.
We have

$\ad^2(e_{pq})(v_i)=(i+pq\delta+u)(i+pq(1+\delta)+u)) v_{i+2pq}$,

$\ad(e_{2pq})(v_i)=(i+2pq\delta+u) v_{i+2pq}$.

$\ad^2(w_{pq})(w_i)=j (j-pq)w_{i+2pq}$

$\ad(w_{2pq})(w_i)=j-2pq w_{i+2pq}$.

We deduce that the identity

$$\frac{(i+pq\delta+u)(i+pq(1+\delta)+u))}{(i+2pq\delta+u)}=
\frac{(i-pq)j}{i-2pq}$$

\noindent for infinitely many integers $i$. It follows easily that
$\delta=-1$ and $u=0$.
\end{proof}

\subsection{Identification of the tails.}

\begin{lemma}\label{strictNoetherianity}  Let $\cL\in\cH$. Then $\overline{K}\otimes_K \cL$ is also in $\cH$.
\end{lemma}

\begin{proof} By \cite{Mat26} a graded Lie algebra is  Noetherian if
$\dim\fm/[\fm,\fm]<\infty$ for all graded subalgebras $\fm$. If $\cL$ belongs to class $\cH$, then all graded subalgebras of $\overline{K}\otimes_K \cL$ are defined over $K$, thus $\overline{K}\otimes_K \cL$ is  Noetherian.
\end{proof}

\begin{lemma}\label{crux} Let $\cL\in \cH$. If
$\Deg(\cL)$ is cofinite in $\Z^+$,
then 

\centerline{$\cL_{\geq M}\simeq W_{\geq M}$}

\noindent for some $M$.
\end{lemma}

\begin{proof} In view of Lemmas \ref{Hilbert} and \ref{strictNoetherianity},
we may assume that $K$ is algebraically closed.
Since the core of $\cL$ is finite-dimensional, replacing $\cL$ by a suitable tail, we may further assume that

\centerline{$\Core({\cL})=0$ and 
 $\Deg({\cL})=\Z_{\geq p}$}
 
 \noindent  for some positive integer $p$.

By Lemma \ref{basis}, the Lie algebra 
$\cL$ has a basis $\{ v_i\mid i\geq p\}$,  such that

\begin{align*}
[v_{np}, v_{mp}]&=(m-n)p v_{(n+m)p},\,\, \forall n,m \geq 1\\
[v_{np},v_{i}]&=(np-i) v_{np+i}, \,\,\forall n\geq 1, i\geq C_1(p)
\end{align*}

 For distinct integers $i, j\geq p$,  define $\lambda_{i,j}\in K$ by the equations

\centerline{$[v_{i},v_{j}]=(j-i) \lambda_{i,j} v_{i+j}$.} 

\noindent For convenience, set  $\lambda_{i,i}=\lambda_{i,i+p}$.

We shall prove that, for sufficiently large \(i,j\), the constants   $\lambda_{i,j}$ depend only on the residue classes of $i$ and $j$  modulo $p$. The resulting function on $\Z/p\Z$) will turn out to be a multiplicative $2$-cocycle, as in \cite{IM13}.

\bigskip
\noindent {\it First step: Eventual periodicity.} Let $q\geq p$ be another integer. We claim that
the function $i\mapsto \lambda_{q,i}$ is eventually periodic of period $pq$.

If $q=p$, then $\lambda_{q,i}=1$ for $i\gg0$, so we will assume otherwise.
By Lemma \ref{basis}, $\cL_{\geq q}$ has  basis $w_i$ such that 

\begin{enumerate}
\item[(a)]  $[w_{kq}, w_{\ell q}]=q(\ell-k) w_{p(k+\ell)}$,
\item[(b)] $[w_{kq},w_i]=(i-kq) w_{i+kq}$ whenever $i\geq C_1(q)$.
\end{enumerate}

\noindent   As in the proof of Lemma \ref{basis}, there exists $c\in K^\times$ such that \(w_{npq}=c^nv_{npq}\). Since $K$ contains 
$c^{1/p}$, rescaling the basis $\{w_i\}$, we may assume that
$w_{npq}=v_{npq}$ for any $n\geq 1$.

Write \(v_i=t_iw_i\), with $t_i\in K^\times$. Comparing the actions of \(v_{pq}=w_{pq}\) in the two bases gives
\[
t_{i+pq}=t_i
\]

Write  $v_i=t_i w_i$, with $t_i\in K^\times$. 
 Comparing the actions of $v_{pq}=w_{pq}$ in the two bases gives

\centerline{ $t_i=t_{i+pq}$ for all sufficiently large $i$.}

\noindent Moreover

\centerline{$\lambda_{q,i}=\frac{t_q t_i}{t_i+q}$.} 

\noindent Hence
$i\mapsto \lambda_{q,i}$ is periodic of period $pq$ for $i\gg0$.

\bigskip
{\it Second step: Reduction of the period to $p$.} 
We now show that $p$ itself is an eventual period of $i\mapsto\lambda_{q,i}$ for every $q\geq C_1(p)$.

As before, we can  assume $q> p$.

  By the previous point we have

\centerline{
$\lambda_{q,i}=\lambda_{q,i+pq}$ and $\lambda_{q+p,i}=\lambda_{q+p,i+p(p+q)}$}

\noindent for any $i>C$ for a certain constant $C$. Set $T=pq(p+q)$.
For $i>C$, the  Jacobi identity  for $v_p, v_q$ and $ v_i+nT$ provides the identity:

\begin{align*}
(q+i+nT-p)(i+nT-q)a
=&(q-p)(i+nT-q-p)b\\
&+(i+nT-p)(i+nT+p-q)c.
\end{align*}

\noindent where $a=\lambda_{q,i}$, $b=\lambda_{q+p,i}$ and 
$c=\lambda_{q,i+p}$.

Identifying the  coefficient in $n^2$ we deduce that $a=c$, that is 
$\lambda_{q,i}=\lambda_{q,i+p}$, which proves the claim.

\bigskip
\noindent {\it Step 3: Uniform periodicity.}  he bound on $i$ obtained in Step 2 may depend on $q$. We now show that it can be chosen independently.

More precisely, there exists $C_2(p)\geq C_1(p)$
such that  
$\lambda_{q,i}=\lambda_{q,i+p}=\lambda_{q+p,i}$ 
whenever $q\geq C_1(p)$ and $i\geq C_2(p)$.

Set $Q=\{C_1(p), \dots, C_1(p)+p-1\}$. Since $Q$ is a finite set, there is 
 a constant $C_2(p)\geq C_1(p)$
such that   $\lambda_{q,i}=\lambda_{q,i+p}$ for any $q\in Q$ and $i\geq C_2(p)$.

Let now $q\geq C_1(p)$. If $q$ is a multiple of $p$, or if $q\in Q$, the claim is already proved. Otherwise we have $q=q'+\ell p$ for some $q'\in Q$ and $\ell>0$.

Applying the Jacobi identity to $v_{\ell p}$, $v_q'$,  and $v_{i+np}$, we obtain

$$\lambda_{q,i}(q'-\ell p)(i-\ell p-q') +\lambda_{q', i+lp}(i-lp)(lp+i-q')=
\lambda_{q',i}(i-q')(q'+i-lp)$$

Since $q'$ belongs to $Q$, we deduce that $\lambda_{q', i+lp}=\lambda_{q',i}$ and therefore

\centerline{$\lambda_{q,i}(q'-\ell p)(i-q)= \lambda_{q',i}(q'-\ell p)(i-q)$.}

We conclude that $\lambda_{q,i}=\lambda_{q',i}$. In the case $q\neq i$ this follows from the previous equation. Otherwise, we use that 
$\lambda_{q,i+p}=\lambda_{q',i+p}$ to reach the same conclusion.

Hence it follows that the map $i\mapsto \lambda_{q,i}$ is periodic of period $p$
for $i>C_2(p)$. Moreover the equations 
$\lambda_{q'+\ell p,i}=\lambda_{q',i}=\lambda_{q'+(\ell+1) p,i}$ implies that
$\lambda_{q,i}=\lambda_{q+p,i}$. 

\bigskip
{\it Last step: Elimination of the cocycle.}
For $a,b\in\Z$, set

\centerline{
$\gamma(a,b):=\lambda_{a+np,b+mp}
\qquad(n,m\gg0)$.}

By Step 3, $\gamma(a,b)$ is well defined and depends only on the residue classes of $a$ and $b$ modulo $p$.

By Step 1, $\gamma(a,b)$ is a nonzero scalar.
Set

\begin{align*}
A&=\gamma(a,b)\gamma(a+b,c),\\
B&=\gamma(b,c)\gamma(b+c,a),\\
C&=\gamma(c,a)\gamma(c+a,b).
\end{align*}

The Jacobi identity gives

\begin{align*}
&(j-i)(k-i-j)A\\
&\quad +(k-j)(i-j-k)B\\
&\quad +(i-k)(j-k-i)C=0
\end{align*}

for all sufficiently large $i,j,k$ in the respective residue classes. Comparing the coefficients of $i^2,j^2,k^2$ gives

\centerline{$A=B=C$.}

Thus

\centerline{$\gamma(a,b)\gamma(a+b,c)=\gamma(a, b+c) \gamma(b,c)$.}

\noindent that is  is a 2-cocycle of $\Z/p\Z$ with values in $K^*$. Since $K$ is algebraically closed,  $K^*$ is $p$-divisible, thus

\centerline{ $H^2(\Z/p\Z; K^*)=0$.}

\noindent  Therefore there exists a function $i\mapsto s_i$ which is periodic of period $p$ such that

\centerline{$\lambda_{i,j}=\frac{s_{i+j}}{s_i s_j}$ for any $i, j\geq C_2(p)$,}

\noindent for all sufficiently large $i,j$. Setting $e_i=s_iv_i$, we obtain

\centerline{$[e_i,e_j]=(j-i) e_{i+j}$,}

\noindent as required.
\end{proof}

\subsection{Extension of the embedding.}

\begin{lemmaext}\label{locder} Let $\fm $ be an ideal of a Lie algebra $\fh$. Let $L$ and $V$ be two other Lie algebras, each of them containing $\fh$  as a subalgebra.
Assume 
\begin{enumerate}
\item[(a)] $[L,\fm]\subset \fh$,
\item[(b)] $C_L(\fm)=0$ and $C_V(\fm)=0$, and 
\item[(c)] $H^1(\fm, V)=0$, where $V$ is viewed as an $\fm$-module.
\end{enumerate}

Then the embedding $\fh\hookrightarrow V $ extends uniquely to an embedding  of Lie algebras
$L\hookrightarrow V$.
\end{lemmaext}

\begin{proof} Given an $\fm$-module $M$, we write  $\Der(\fm,M)$ for the space of derivations from $\fm$ to $M$. Notice that $\Der(\fm,M)$ is an $\fm$-module.

Since $C_V(\fm)=0$ and $H^1(\fm, V)=0$, we deduce that 
$\Der(\fm,V)\simeq V$ as an $\fm$-module. Since $C_L(\fm)=0$, there  are embeddings

\centerline{$L\hookrightarrow \Der(\fm, \fh)\hookrightarrow \Der(\fm, V)\simeq V$,}

\noindent from which we deduce an embedding of $\fm$-module

\centerline{$F: L \hookrightarrow  V$.}

\noindent We now prove that $F$ is a Lie algebra homomorphism. 
Set $\Delta(x,y)=F([x,y))-[F(x),F(y)]$. It is clear that $F(x)=x$ for any 
$x\in \fm$. The $\fm$-equivariance implies that

\centerline{$\Delta(\fm,L)=0$.}

We observe that $\ad(a)\ad(b)(L)\subset \fm$ for any $a,b\in \fm$. Using that 
$\Delta$ is skew-symmetric and $\fm$-equivariant, we conclude that

\centerline{$\ad(a)\ad(b)\ad(c)\Delta(L,L)=0$, for any $a,b,c$ in $\fm$.}

It follows that $\Delta(L,L)$ is a nilpotent $\fm$-module in $V$. Since

\centerline{$C_V(\fm)=0$,}

\noindent  the $\fm$-module $V$ contains no trivial submodule, hence
$\Delta(L,L)=0$. It follows that $F$ is a Lie algebra homomorphism.
\end{proof}

\begin{MainB}\label{thmB} Let $\cL=\oplus {\cL_n}$ be an infinite-dimensional  Noetherian 
graded Lie algebra satisfying
\begin{enumerate}
\item[(a)] $\Core({\cL})=0$
\item[(b)] $\dim {\cL}^-<\infty$
\item[(c)] $\dim {\cL_n}\leq 1$ for $n\gg0$.
\end{enumerate}

Then $\cL$ is a graded subalgebra of finite codimension in $W(d)$,
where $d=\gcd(\Deg(\cL))$.
\end{MainB}

\begin{proof} By hypothesis, there is an integer $N>0$ such that 
$\cL_{\geq N}$ belongs to class $\cH$. Moreover by Lemma \ref{core}, we have 
$\Core\cL_{\geq N}=0$. 

By Lemma \ref{degree}, there is an integer $d>0$ such that 
$\Deg(\cL_{\geq N})$ is cofinite in $d\Z^+$. It follows  that
for $n$ not divisible by $d$, the space
$[{\cL}_{\geq N}, {\cL}_n]$ has finite dimension,
which implies that  ${\cL}_n$ lies in the core of ${\cL}$. Hence, 
${\cL}_n=0$.
Hence we have 

\centerline{$\Deg({\cL})\subset d\Z$.}

After  rescaling the grading, we can assume that $d=1$.
By Lemma \ref{crux}, increasing \(N\) if necessary, we may identify

\centerline {$\cL_{\geq N}\simeq W_{\geq N}$.}

Since $\dim {\cL}^-<\infty$, there exists $k\geq 0$ such that 
$\Deg({\cL})\subset \Z_{\geq -k}$.  Set

\begin{align*}
 \fm =& {\cL_{\geq N+k}}\\
 \fh=& {\cL_{\geq N}}\\
 L=& {\cL}\\
 V=&\Vir
\end{align*}

Clearly the Lie algebras $\fm, \fh, L$ and $V$ satisfy the hypotheses 
(a) and (b) of the Lemma \ref{locder}. Moreover we have 
$H^1(\fm,V)=0$ by Theorem \ref{thmA}. It follows that
$\cL$ is a graded Lie subalgebra of $\Vir$. Since $\cL^-$ is 
finite-dimensional
and $\gcd(\Deg({\cL^+}))=1$, it is easy to see that $\cL$ is in fact a Lie subalgebra of $W$, which completes the proof.
\end{proof}

\section{Modification of the filtration}

Let $\fg$ be a infinite-dimensional simple Lie algebra endowed with a filtration

\centerline{$\cF_1\fg\subseteq\cF_2\fg\subseteq\cdots$}

\noindent satisfying the hypotheses of the Main Theorem, namely
\begin{enumerate}
\item[(a)] $\dim\cF_n\fg<\infty$ for all $n$,
\item[(b)] $\dim(\cF_{n+1}\fg/\cF_n\fg)\leq 1$
for $n\gg 0$, and
\item[(c)] $\cL:=\gr_\cF\fg$ is Noetherian.
\end{enumerate}

Theorem B determines $\cL$ only modulo its core.
Our aim in this section is to construct a new filtration
$\cF'_*$ of $\fg$ satisfying the same conditions and such that

\centerline{$\Core(\gr_{\cF'}\fg)=0$.}

\noindent Moreover, the two filtrations will coincide in all sufficiently large degrees.

To this end, we allow filtrations indexed by $\Z$
and bounded below, i.e., such that
$\cF'_n\fg=0$ for $n\ll 0$.
We extend the original filtration to $\Z$ by setting $\cF_n\fg =0$ for $n\leq 0$.

We now define two functions
$v,v'\colon\fg\to\Z\cup\{-\infty\}$ by

\begin{align*}
v(x)&:=\inf\{n\in\Z\mid x\in\cF_n\fg\},\\
v'(x)&:=\inf\{k\in\Z\mid
[x,\cF_n\fg]\subseteq\cF_{n+k}\fg
\text{ for }n\gg 0\}.
\end{align*}

\noindent Thus $v'(x)$ measures the asymptotic shift of the filtration induced by $\ad(x)$.

For each $n\in\Z$, set

\centerline{$
\cF'_n\fg=\{x\in\fg\mid v'(x)\leq n\}$.}

It follows from the Jacobi identity that

\centerline{$
[\cF'_n\fg,\cF'_m\fg]\subseteq\cF'_{n+m}\fg$
for all $n,m\in\Z$.}

\noindent Moreover, since $v'\leq v$, we have
$\cF_n\fg\subseteq\cF'_n\fg$ for all $n\in\Z$.

\begin{lemma}\label{newfil}
The filtration $\cF'_*$ has the following properties.
\begin{enumerate}
\item[(a)] $\cF_n\fg=\cF'_n\fg$ for $n\gg0$,
\item[(b)] $\cF'_{n}\fg=0$ for $n\ll0$, and
\item[(c)] $\gr_{\cF'}\fg$ is Noetherian and has trivial core.
\end{enumerate}
\end{lemma}

\begin{proof}  For $x\in\fg\setminus\{0\}$, let $\bar x\in \cL$ denote its principal symbol. By definition,

\centerline{$v'(x)<v(x)
\quad\Longleftrightarrow\quad
[\bar x,\cL_n]=0\quad\text{for }n\gg0$.}

Hence, by Lemma \ref{core},

\centerline{$
v'(x)<v(x)
\quad\Longleftrightarrow\quad
\bar x\in\operatorname{Core}(\cL)$.}

 Fix an integer $N>0$ such that 

\centerline{$\Core(\cL)\subset\cL_{<N}$.} 

Then $v'(x)=v(x)$ whenever $v(x)\geq N$. Consequently,

 \centerline{$\cF_n\fg=\cF'_n\fg$ for $n\geq N$,}
 
\noindent proving Assertion (a).

By Assertion (a), the spaces \(\mathcal F'_n\mathfrak g\) are finite-dimensional. Hence the descending chain

\centerline{$
\cF'_0\mathfrak g\supseteq
\cF'_{-1}\mathfrak g\supseteq\cdots$}

\noindent stabilizes. Its intersection is a finite-dimensional ideal of $\fg$ , and therefore vanishes by simplicity. This proves 
Assertion (b).

Set $\cL'=\gr_{\cF'}\mathfrak g$.
Since $\cL$ and $\cL'$ have a common tail,
$\gr_{\cF'}\fg$ is Noetherian.  
 By definition of $v'$, the operator 
$\ad(y)$ has infinite rank for any nonzero homogeneous element 
$y\in\cL'$.  Hence $\LCore(\gr_{\cF'}\fg)=0$, proving Assertion (c).
\end{proof}

\begin{cor}\label{new} The Lie algebra $\fg$  admits a filtration

\centerline{$\cG_{-1}\fg\subseteq \cG_{0}\fg\subseteq \cG_{1}\fg
\subseteq\cdots$}

\noindent such that $\gr_\cG \fg$  is isomorphic to a subalgebra of $W$ of finite codimension.
\end{cor}

\begin{proof} Set

\centerline{$d=\gcd \Deg(\gr_{\cF'}\fg)$,}

\noindent and define a filtration \(\mathcal G_*\) by

\centerline{$
\cG_n\fg:=\cF'_{nd}\fg
\qquad(n\in\mathbb Z)$.}

Thus $\gr_{\cG}\fg\) is obtained from $\gr_{\cF'}\fg$ by rescaling the grading. In particular, it is Noetherian, has trivial core and satisfies

\centerline{$
\gcd\\Deg(\gr_{\cG}\fg))=1$.}

By Theorem B, it is isomorphic to a graded subalgebra of finite codimension in $W$. In particular, $\cG_n\fg=0$ for $n<1$.
\end{proof}

\section{Proof of the Theorem}

Throughout Subsections 7.1–7.4,  wefix  a simple  Lie algebra $\fg$ endowed with a filtration $\cF_*$ such that

\centerline{$\cL:=\gr_{\cF}\fg$}

\noindent is a graded subalgebra of finite codimension in $W$.

\subsection{Polynomial identities of the Witt algebra.}

A Lie polynomial $P(x_1,\ldots,x_n)$ is called a {\it polynomial identity} of a Lie algebra $L$ if

\centerline{$P(\xi_1,\dots,\xi_n)=0$}

\noindent for any elements $\xi_1,\dots,\xi_n$ in $L$. Clearly, every polynomial identity of $W$ is also a polynomial identity of
$\Vir$ and of $\Vir[[t]]$.

\begin{lemma}\label{PI} The Lie algebra $\fg$ satisfies all polynomial identities of $W$.
\end{lemma}

\begin{proof}
For any integer $n\in \Deg(\cL)$,
choose a lift $E_n\in \cF_n\fg$ of  $e_n$ modulo
$\cF_{n-1}\fg$. We may then write

\centerline{$[E_n,E_m]=\sum_{k\geq 0}\, c_{n,m}^k E_{n+m-k}$,}

\noindent where $c_{n,m}^k\in K$, with the convention that $E_\ell=0$ whenever $\ell\notin\Deg(\cL)$.Since the filtration is bounded below, the sum is finite.

Let $\fg_t$ be the free $K[t]$-module with basis
$\{E_n\mid n\in\Deg(\cL)\}$, endowed with the Lie bracket

\centerline{$[E_n,E_m]_t
=\sum_{k\geq0}c_{n,m}^kt^kE_{n+m-k}$.}

\noindent Its specializations at $t=0$ and $t=1$ are $\cL$ and $\fg$, respectively.

By Theorem A,

\centerline{$H^2(\cL,\mathrm{Vir})=0$.}

\noindent Hence the inclusion $\cL\hookrightarrow\Vir$ lifts to a $K[t]$-linear Lie algebra homomorphism

\centerline{$\Phi:\fg_t\hookrightarrow\Vir[[t]]$.}

\noindent Since the reduction of $\Phi$ modulo $t$ is injective, so is $\Phi$.

Consequently, $\fg_t$ satisfies all polynomial identities of $W$, and so does its specialization $\fg$ at $t=1$.
 \end{proof}

\subsection{Half-derivations}
Let $L$ be a Lie algebra. We denote by $\Der_{1/2} L$ the space of all half-derivations of $L$. 
In general, half-derivations need not commute, and their composition need not be a half-derivation. Recall that a Lie algebra  $L$ is called {\it prime} if

\centerline{$[\fa,\fb]=0
\quad\Longrightarrow\quad
\fa=0\quad\text{or}\quad\fb=0$,}

\noindent for any two ideals $\fa$ and $\fb$ of $L$.

\noindent Filippov \cite{Filippov} proved the following surprising result.

\begin{Filippovthm} If the Lie algebra $L$ is  prime, then
 $\Der_{1/2} L$ is a commutative subalgebra of $\End L$.
\end{Filippovthm}

Given an $L$-module $M$, 
a linear map $D:L\to M$ is called a {\it half-derivation with values} in $M$ if

\centerline{$D([x,y])=\frac{1}{2} \big(x\cdot D(y)-y\cdot D(x)\big)$.}

Zusmanovich \cite[Theorem 2.1]{Zusmanovich}  proved that every half-derivation of $W$  is multiplication by a polynomial. The following lemma extends his result to graded subalgebras of finite codimension in $W$.

\begin{lemma}\label{generalized} Let ${\cL}\subset W$ be a graded subalgebra of finite codimension.  
\begin{enumerate}
\item[(a)] Any half-derivation $D:{\cL}\to \Vir$ is a multiplication by a Laurent polynomial.
\item[(b)] In particular 

\centerline {$\Der_{1/2}({\cL})=
\{L_f\mid f\in K[z],  f{\cL}\subset {\cL}\}$.}
\end{enumerate}
\end{lemma}

\begin{proof} By definition $\Deg({\cL})$ is cofinite in $ \Z_{\geq-1}$ and

\centerline{${\cL}=\bigoplus_{i\in \Deg({\cL})}Ke_i$.} 

Let $D:{\cL}\to \Vir$ be a half-derivation. Since ${\cL}$ is finitely generated and any half-derivation is determined by its values on a set of generators,  we can assume that 
$D$ is homogeneous  of degree $d$. Accordingly,  write 

\centerline{$D(e_i)=a_i e_{i+d}$.}

\bigskip\noindent
{\it Step 1: The \(a_i\) are eventually constant.} Set 

\centerline{$S=\{k\in\Deg({\cL})\cap \Z_{>0}\mid nk\in\Deg({\cL})\,\forall n\geq 1$\,
and \,$5k\neq d\}$.}

\noindent We claim that the scalars $a_k$, for $k\in S$, are all equal.

For $k\in S$, applying $D$ to the relation 

\centerline{$
[e_k,[e_k,[e_k,e_{2k}]]]
=6k[e_{2k},[e_k,e_{2k}]]$}

\noindent we obtain

\centerline{$
(d-5k)(d^2-dk+6k^2)(a_{2k}-a_k)=0$.}

\noindent Since $d\neq5k$ and $d^2-dk+6k^2>0$, we deduce $a_k=a_{2k}$. Since $e_k$ and $e_{2k}$ generate the subalgebra
$W^+(k):=\oplus_{n>0} K e_{nk}$,
$D$ coincides on $W^+(k)$ with multiplication by $a_kz^d$. Hence $a_{nk}=a_k$ for all $n\geq1$.

Let $\ell$ be another element of $S$. We have

\centerline{$a_{\ell}=a_{k\ell}=a_k$,}

\noindent which proves the claim.

\bigskip\noindent
{\it Step 2: Conclusion.} We claim that $D=a L_{z^d}$, where $a$ is the common
value of $a_k$ for $k\in S$.

Replacing $D$ by $D-a L_{z^d}$ if necessary, we may assume that $a=0$. Since $D$ has finite rank and $\Core(\cL)=0$, we have

\centerline{$D=0$}

\noindent by Lemma \ref{core}(d).
\end{proof}

\subsection{Razmyslov's canonical algebra}

Following Razmyslov \cite{Razmyslov}, we associate with any Lie algebra $L$ the unital associative subalgebra

\centerline{$R(L)\subseteq\End L$}

\noindent generated by the operators

\centerline{$\theta(x_1,x_2,x_3):=\sum_{\sigma\in S_3}\epsilon(\sigma) 
\ad(x_{\sigma(1)})\ad(x_{\sigma(2)})\ad(x_{\sigma(3)}),$}

\noindent where $x_1, x_2, x_3$ range over $L$.
By construction, $R(L)$ is stable under the adjoint action of $L$ on 
$\End L$, so $L$ acts by derivations on $R(L)$.

\begin{lemma}\label{RazFil}
Let $L$ be a Lie algebra satisfying all polynomial identities of the Witt algebra $W$. 
Then $R(L)$ is a commutative subalgebra and consists of half-derivations.
\end{lemma}

\begin{proof} Both the commutativity of 
$R(L)$ and the inclusion 

\centerline{
$R(L)\subseteq\Der_{1/2} L$}

\noindent  can be expressed by polynomial identities. It therefore suffices to prove both assertions for $L=W$. 

For $x_i=f_i\frac{\d}{\d z}$,  $1\leq i\leq 3$, a direct computation gives

\centerline{$\theta(x_1,x_2,x_3)=-2L_{\Wr(f_1,f_2,f_3)}$,}

\noindent where $\Wr(f_1,f_2,f_3)$ is the {Wronskian determinant}

\centerline{$
\Wr(f_1,f_2,f_3):=\det
\begin{pmatrix}
f_1 & f_2 & f_3 \\
f_1' & f_2' & f_3' \\
f_1'' & f_2'' & f_3''
\end{pmatrix}$.}

Thus $R(W)$ consists of multiplication operators, proving both assertions.
\end{proof}

\subsection{Reconstruction of the curve}

\begin{lemma}\label{final} The algebra $R(\fg)$ is the coordinate ring $K[X]$ of a smooth affine curve $X$ whose unique point at infinity is rational.
 
 Moreover, $\fg=\Vect_X$.
 \end{lemma}

\begin{proof} 

We define an increasing filtration ${\cH}_*$ of the algebra $R(\fg)$ by 
 
\centerline{${\cH}_n=\{a\in R(\fg)\mid a.{\cF}_k\subset{\cF}_{k+n}
\,\,\forall k\}$.}
 
\noindent  Recall that ${\cL}=\gr_\cF \fg$ and set  

\centerline{${\cR}:=\gr_\cH R(\fg)$.} 

We shall establish the following assertions in succession.
 
 \begin{enumerate}
 \item[(a)] $R(\fg)$  is the coordinate ring  of an  irreducible affine curve $X$,
 \item[(b)] $\fg$ is a finitely generated torsion-free $R(\fg)$-module, 
 \item[(c)]$\fg$ embeds in $\Der R(\fg)$,
 \item[(d)] $X$ is smooth,
 \item[(e)] $X$ has a unique point at infinity, which is rational, and
 \item[(f)] $\fg=\Vect_X$.
 \end{enumerate} 
 
 We first prove Assertion (a). By Lemma \ref{PI}, $\fg$ satisfies all polynomial identities of $W$. Hence by
 by Lemma \ref{RazFil}, $R(\fg)$ is a commutative algebra and 
 
\centerline{$R(\fg)\subseteq \Der_{1/2} \fg$.} 
 
\noindent Since the principal symbol of a half-derivation is itself a half-derivation, we deduce ${\cR}\subseteq \Der_{1/2}\cL$.
Moreover,  by Lemma \ref{generalized}, $\Der_{1/2}\cL$ is a subalgebra of $K[z]$. In conclusion, we have shown

\centerline{$R(\cL)\subseteq \cR\subseteq \Der_{1/2}\cL\subseteq K[z]$.}

 For any  three distinct elements $a,b,c$  of $\Deg({\cL})$, a direct computation gives

\centerline{ $\theta(e_a,e_b,e_c)=-2(a-b)(b-c)(c-a) z^{a+b+c}\neq 0$.}

\noindent  Therefore
 $z^{a+b+c}$ belongs to $R(\cL)$. Since 
 $\Deg(\cL)$ contains all sufficiently large integers, so does the set of degrees of $\cR(\cL)\). Consequently,
 ${\cR}$ has finite codimension in $K[z]$. 
 It follows that $\cR(\fg)$ is a finitely generated integral domain of Krull dimension one. This proves Assertion (a).
 
 Since $\cL$ is a finitely generated torsion-free 
$\cR$-module, the same holds for $\fg$ over $R(\fg)$. This proves Assertion (b).

Similarly, $\cL$ acts faithfully on $\cR$, hence $\fg$ embeds in 
$\Der R(\fg)$, proving Assertion (c).

To prove Assertion (d), suppose that $X$ is singular, and let $I$ be the ideal of $R(\fg)$ defining its singular locus.
Since $I$ is $\fg$-invariant, $I\fg$ is an ideal of $\fg$.
Choose a  be a maximal ideal ${\bf m}$ containing  $I$. By
Assertion (b) and Nakayama's Lemma, we have 

\centerline{$\fg/{\bf m}\fg\neq 0$.}

\noindent Thus $I\fg$ is a nonzero proper ideal of $\fg$, which contradicts its simplicity.

For the proof of Assertion (e), consider the function
$v: R(\fg)\to\Z\cup \{-\infty\}$ defined by $v(0)=-\infty$ and 
$v(a)=n$ if $a\in {\cH}_n\setminus {\cH}_{n-1}$ for $a\neq 0$.
Since ${\cR}$ is a domain, it is clear that $-v$ is a 
{\it valuation}, that is

\centerline{$v(a+b)\leq \max(v(a), v(b)),
\qquad v(ab)=v(a)+v(b)$.}

\noindent for all $a,b\in R(\fg)$.

 Since $v$ takes some positive values on $k[X]$,  the valuation 
 $-v$ is centered at a point $P$ at infinity of $X$. Since  $\cH_0=K$,  $P$ is the unique point at infinity. As 
 $\dim\cH_{n+1}R(\fg)/\cH_nR(\fg)=1$  for $n\gg0$,  we have that

\centerline{$\dim\cH_nR(\fg)= n +O(1)$.} 

By the Riemann-Roch theorem, $P$ is a divisor of degree one, so $P$ is rational.

We now prove Assertion (f).  Since $\fg$ is a submodule
of the  projective module of rank one  
$\Vect_X$, we have

\centerline{$\dim (\Vect_X/\fg<\infty)$.}

\noindent By simplicity of $\fg$, the $\fg$-module 
$\Vect_X/\fg$ is trivial, hence  $\fg$ is an ideal.
The simplicity of $\Vect_X$ \cite{Grabowski, Jordan} gives 

\centerline{$\fg=\Vect_X$.}
\end{proof}

\subsection{Proof of the Theorem.}\label{finalproof}
Let $\fg$ satisfy the hypotheses of the Main Theorem. By Corollary \ref{new}, $\fg$ admits a filtration ${\cG}_*$ such that $\gr_\cG \fg$  is a subalgebra of finite codimension in $W$.

Applying Lemma\ref{final}to this filtration completes the proof.
\qed

\end{document}